# BEYOND DIAMETER 5: REGULAR *K*-GEODETIC GRAPHS FROM GENERALIZED POLYGONS, PARTIAL TRUNCATIONS, AND DISTANCE-REGULARITY

**Frasser C.E.**
*Ph.D. in Engineering Sciences, Odessa National Polytechnic University, Ukraine*

## Abstract

A graph is $K$-geodetic if every pair of vertices is joined by at most $K$ shortest paths; the cases where $K = 1, 2, 3$ are called geodetic, bigeodetic, and trigeodetic, respectively. This paper investigates the full truncation of incidence graphs of generalized polygons alongside partial truncation, which yields flag graphs, and compares both constructions with distance-regularity. For the incidence graph of a generalized $n$-gon of order $(q, q)$, full truncation replaces each vertex with a clique to produce a $(q + 1)$-regular, $(q + 1)$-connected bigeodetic graph of diameter $2n$. When $n$ takes the values 3, 4, and 6, this construction yields infinite families of bigeodetic graphs with diameters 6, 8, and 12. In the cubic case $(q = 2)$ for $n = 4$ and $n = 6$, partial truncation of one color class produces strictly trigeodetic, 3-connected flag graphs of diameters 6 and 9. We use the Tutte 12-cage as a distance-regular benchmark: its intersection array guarantees the graph is trigeodetic. While its full truncation is bigeodetic, the 60-vertex flag graph derived from the generalized quadrangle $GQ(2, 2)$ is trigeodetic yet not distance-regular. Alongside proving the principal path-counting and connectivity results, we explain the role of the symmetric 2-$(15, 7, 3)$ design, separate formal theorems from supplied computational counts and open research questions, and establish a general structural obstruction showing that no bipartite graph with a minimum degree of at least three can be bigeodetic. By situating these results within incidence geometry, combinatorial designs, and distance-regularity, this work provides a unified foundation for comparing geodetic, bigeodetic, and trigeodetic graphs within their broader classification program.

## 1. Introduction

### 1.1. Background and Motivation

The diameter $D$ of a connected graph measures the greatest shortest-path distance between any pair of vertices. A fundamental question in extremal and structural graph theory is how relaxing the uniqueness of shortest paths, by permitting at most $K$ shortest paths between any two vertices, affects the maximum achievable diameter when both regularity and vertex-connectivity greater than or equal to 3 are required. In the geodetic case $K = 1$, this question remains open: while infinite families of 3-connected regular geodetic graphs are known up to diameter 5, it is unknown whether any 3-connected regular geodetic graph exists with diameter $D \geq 6$, or even whether the diameter of 3-connected geodetic graphs is bounded above by 5. Investigating whether $K = 2$ (bigeodetic) or $K = 3$ (trigeodetic) overcomes this barrier is therefore a central motivation for studying generalized $K$-geodetic constructions. Full and partial truncation offer two distinct approaches: full truncation yields bigeodetic graphs of diameters 6, 8, and 12, whereas partial truncation produces trigeodetic cubic examples of diameters 6 and 9. We incorporate our earlier comparison of the Tutte 12-cage and the flag graph derived from $GQ(2,2)$ through the framework of distance-regularity.

## 1.2. The role of combinatorial designs

A balanced incomplete block design (BIBD) is an incidence structure $\mathcal{D} = (X, \mathcal{B})$ with parameters $(v, b, r, k, \lambda)$, where $X$ is a set of $v$ points and $\mathcal{B}$ is a collection of $b$ blocks. Every block contains $k$ points, every point belongs to $r$ blocks, and every pair of distinct points belongs to exactly $\lambda$ blocks. The fundamental identities are $vr = bk$ and $r(k-1) = \lambda(v-1)$.

The parameter $\lambda$ controls the number of common incident blocks for a pair of points. The cases $\lambda = 1,2,3$ provide natural combinatorial settings for geodetic, bigeodetic, and trigeodetic constructions. However, $\lambda$ alone does not prove that an arbitrary graph derived from the design is $K$-geodetic: the graph construction and its distance structure must also be examined.

## 1.3. Beyond the diameter of design-based constructions

The classification framework for $K$-geodetic graphs introduced in [2] motivates the investigation of the flag graphs $\mathrm{Flag}\big(GQ(2,2)\big)$, $\mathrm{Flag}(H(2))$, and also the flag graphs associated with projective-plane designs [3] as direct constructions arising from finite incidence geometries, analyzed through the lens of distance-regularity and algebraic graph theory. Furthermore, survey [1] outlines constructions of geodetic, bigeodetic and trigeodetic blocks derived from BIBDs. These constructions demonstrate how prescribed incidence multiplicities regulate the number of shortest paths (geodesics) between nonadjacent vertices. While these BIBD-based $K$-geodetic graphs yield 3-connected graphs with diameter 4 or 5, the examples examined below extend the structural comparison to diameter 6.

Two cubic graphs of diameter 6 are particularly relevant:

1. **The Tutte 12-cage.** The unique $(3,12)$-cage is a 3-regular, bipartite, distance-regular graph on 126 vertices with 189 edges, girth 12, and diameter 6. Because its girth equals twice its diameter ($\mathrm{g} = 2D = 12$), every pair of vertices at distance $i \leq 5$ is joined by a unique geodesic, whereas antipodal vertices (vertices whose shortest-path distance equals the diameter of the graph) at distance 6 are joined by precisely 3 geodesics; consequently, the graph is strictly trigeodetic (Fig. 1).

2. **The flag graph derived from $\boldsymbol{GQ(2,2)}$.** This is a 3-regular graph on 60 vertices (and 90 edges) of diameter 6 that is trigeodetic without being distance-regular (Fig. 2).

To distinguish their underlying structures, a precise incidence-geometric clarification is necessary for both graphs:

- **Underlying geometry of the Tutte 12-cage:** The Tutte 12-cage is the point-line incidence (Levi) graph of the generalized hexagon $GH(2,2)$, specifically, the split Cayley hexagon $H(2)$ and its point-line dual, each comprising 63 points and 63 lines with 3 points per line and 3 lines per point. By contrast, the incidence graph of the generalized quadrangle $GQ(2,2)$ is the Tutte–Coxeter graph (the Tutte 8-cage), a symmetric cubic graph on 30 vertices with girth 8 and diameter 4 (making it trigeodetic since $c_4 = 3$).

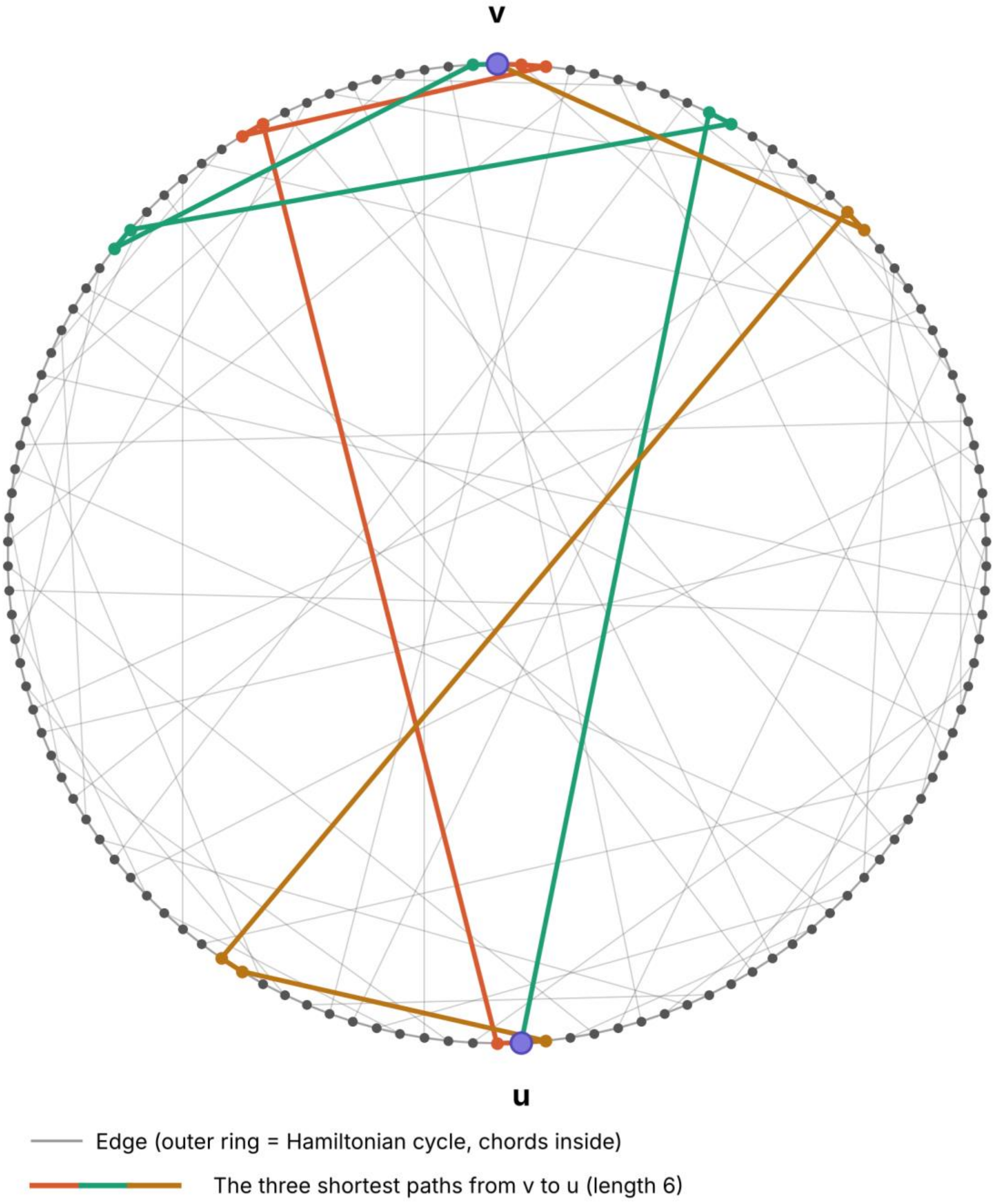

Fig. 1. The Tutte 12-cage.

- **The flag graph $\text{Flag}\big(GQ(2,2)\big)$:** Derived from the incidence structure of $GQ(2,2)$ (the doily), this graph takes its 15 points and 45 flags as the 60 vertices, connecting them via point-flag incidence and line-collinearity. Graph-theoretically, $\text{Flag}\big(GQ(2,2)\big)$ is a partial truncation of the Tutte–Coxeter graph (the bipartite Levi graph of $GQ(2,2)$), obtained by replacing its 15 “line” vertices with triangles ($\mathcal{K}_3$) while leaving its 15 “point” vertices untouched.

The second example demonstrates that trigeodetic graphs of large diameter can arise from incidence-geometric constructions even when the resulting graph lacks distance-regularity or vertex-transitivity.

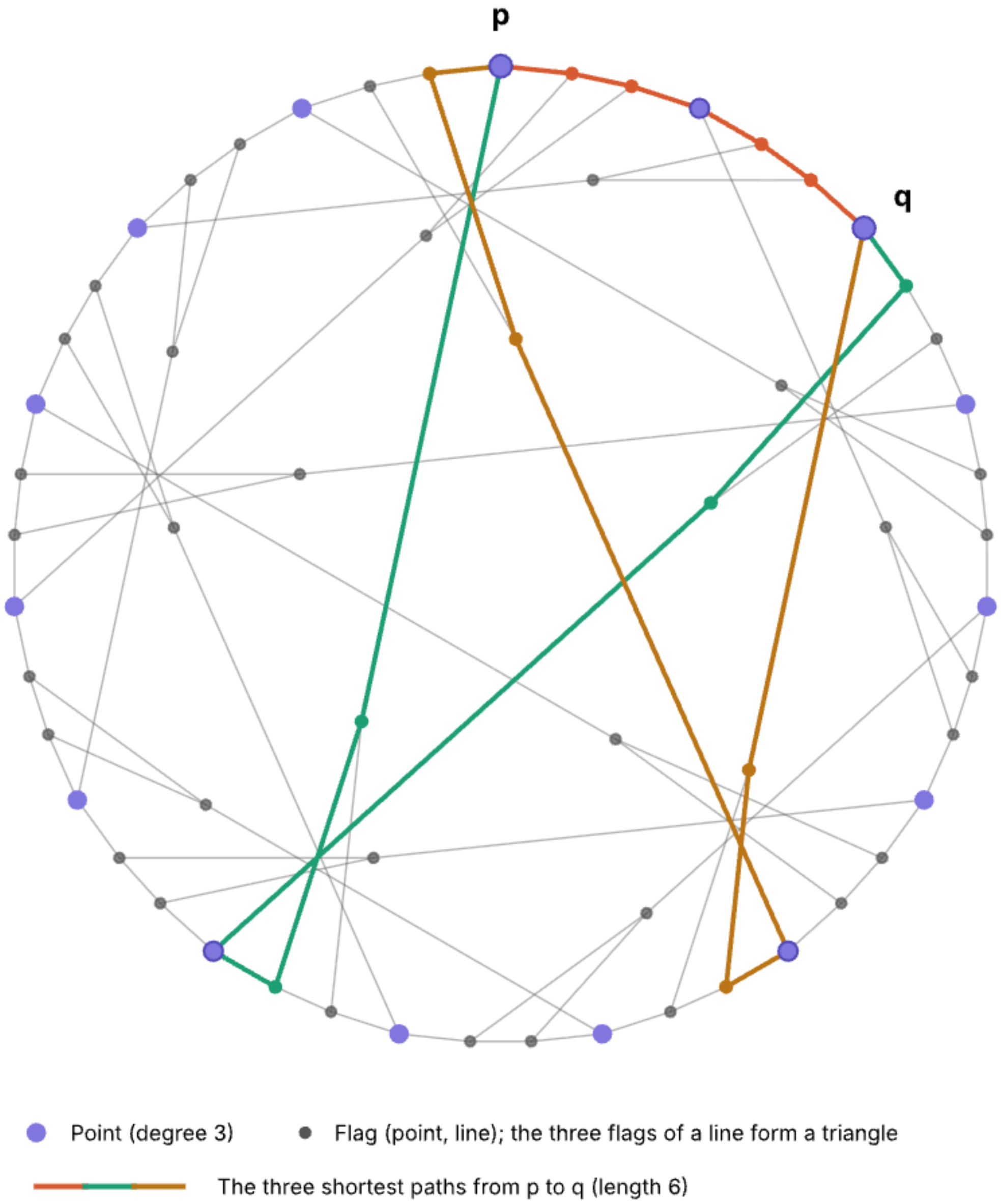

Fig. 2. The $\text{Flag}\big(GQ(2,2)\big)$.

**Remark 1.1.** In graph theory, *partial truncation of one color class* describes the exact operation of replacing every vertex in one side of a bipartite graph with a clique (in this case, a triangle), while leaving the other side untouched. Let us break down the terminology.

- *One color class*: The starting point is the *Tutte-Coxeter graph* (the 30-vertex Levi/incidence graph of $GQ(2,2)$). Because it is a bipartite graph, its vertices split into two independent sets, or *color classes*, of 15 vertices each:

  1. The *point class* ($\mathcal{P}$, 15 vertices).
  2. The *line class* ($\mathcal{L}$, 15 vertices).

- *Truncation*: Originally conceived as a geometric operation (cutting off the corners of a polyhedron), *truncating a vertex* in a 3-regular (cubic) graph means replacing that degree-3 vertex with a *triangle* ($\mathcal{K}_3$), where each of the 3 incident edges connects to a distinct vertex of the new triangle.

- *Full truncation* replaces *all* 30 *vertices* of the Tutte-Coxeter graph with triangles, yielding a 90-vertex cubic graph.

- *Partial truncation*: Instead of truncating the entire graph, you apply the vertex-to-triangle replacement to only a *subset of vertices*, specifically, to just *one color class* (the 15 line vertices $\mathcal{L}$).

Here we have the vertex math. Applying partial truncation to the 30-vertex Tutte-Coxeter graph directly produces our 60-vertex graph:

- *Point color class* (*Untouched*): 15 vertices $\cdot\ 1 =$ 15 vertices.
- *Line color class* (*Truncated into* $\mathcal{K}_3$): 15 vertices $\cdot\ 3 =$ 45 vertices.
- *Total*: $15 + 45 = 60$ vertices.

Because $GQ(2,2)$ is *self-dual* (its point and lines are structurally interchangeable), it does not matter whether you truncate the point color class or the line color class; both produce the exact same 60-vertex graph up to isomorphism.

**Remark 1.2.** Both the original Tutte 12-cage of diameter 6 and the Tutte-Coxeter graph of diameter 4 are trigeodetic and distance-regular. In contrast, their full truncations with triangles yield the graphs of Figures 3 and 5, which are bigeodetic, non-distance-regular graphs of diameters 12 and 8, respectively.

## 2. Mathematical Framework

### 2.1. Geodetic properties and shortest paths

Let $G = (V, E)$ be a finite, connected, simple graph. For two vertices $u, v \in V$, denote by $d(u, v)$ their graph distance and by $\sigma(u, v)$ the number of shortest paths (geodesics) joining them. A graph is called $K$-geodetic if $\sigma(u, v) \leq K$ for all pairs $u, v$.

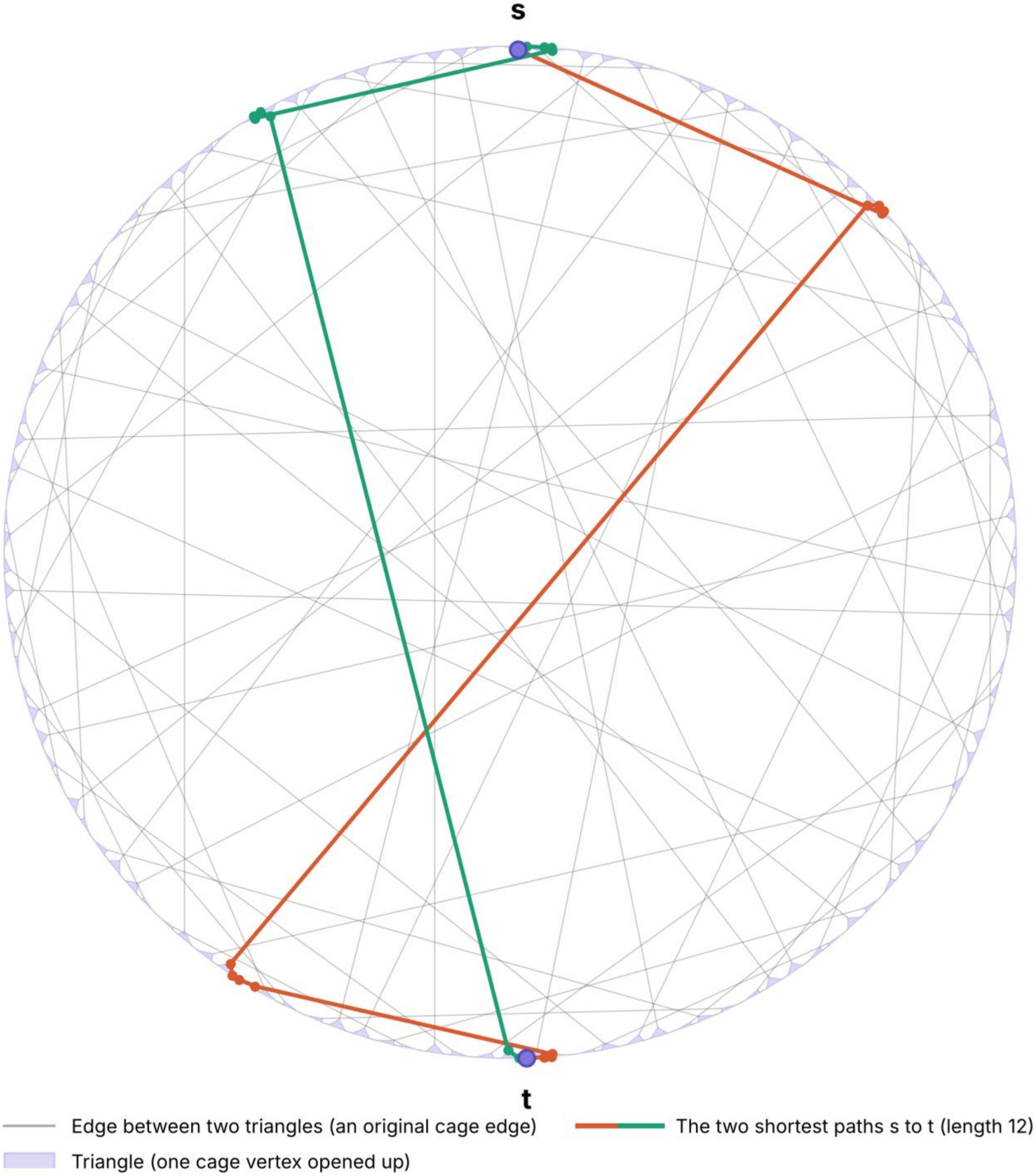

Fig. 3. The Truncated Tutte 12-cage

(Fig. 4 illustrates the anatomy of the 2 geodesics shown in Fig. 3, specifically, two internally vertex-disjoint shortest paths of length 12 between vertices $s$ and $t$).

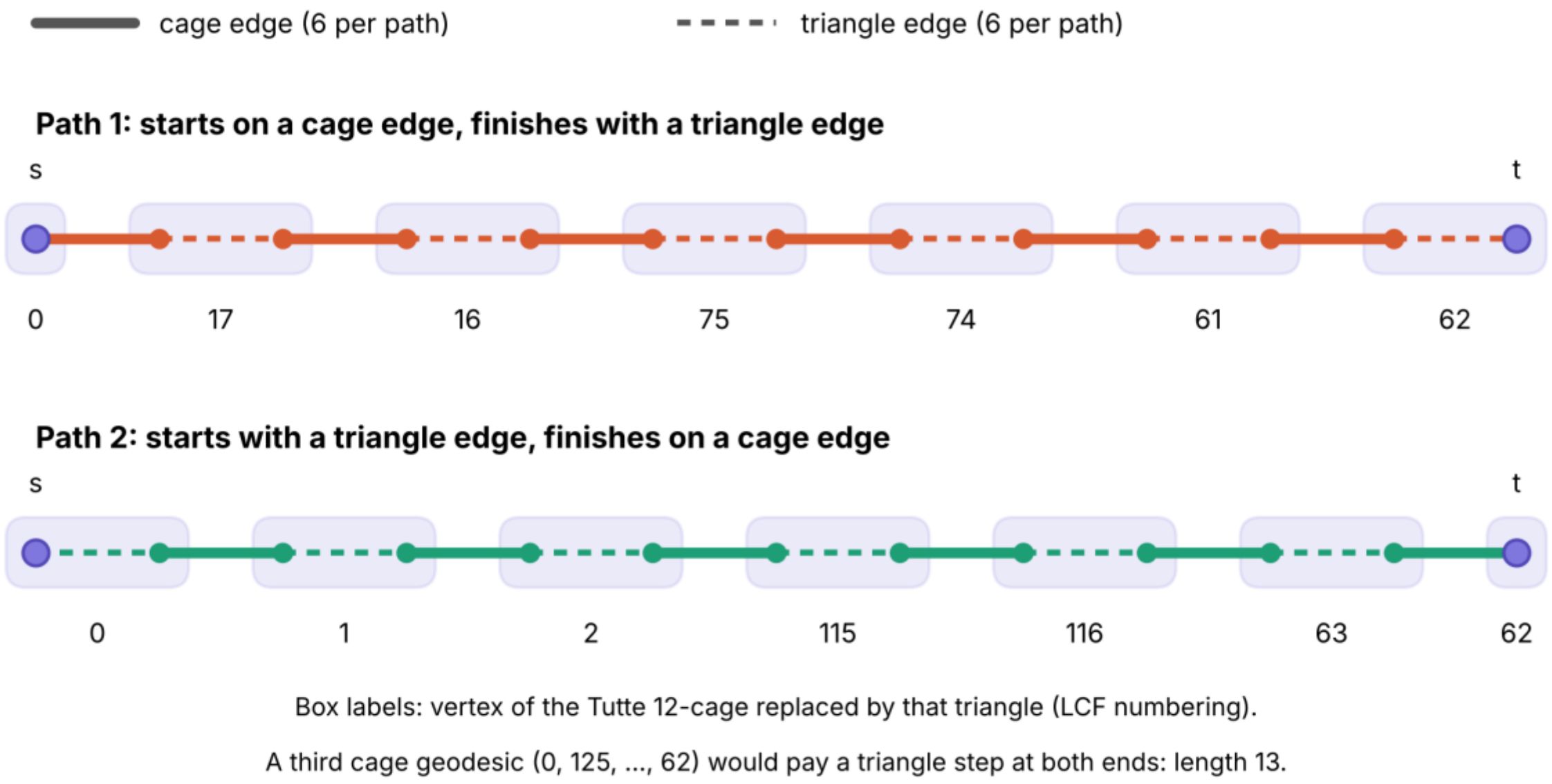

Fig. 4. The Two Shortest Paths of Length 12 between Vertices $s$ and $t$

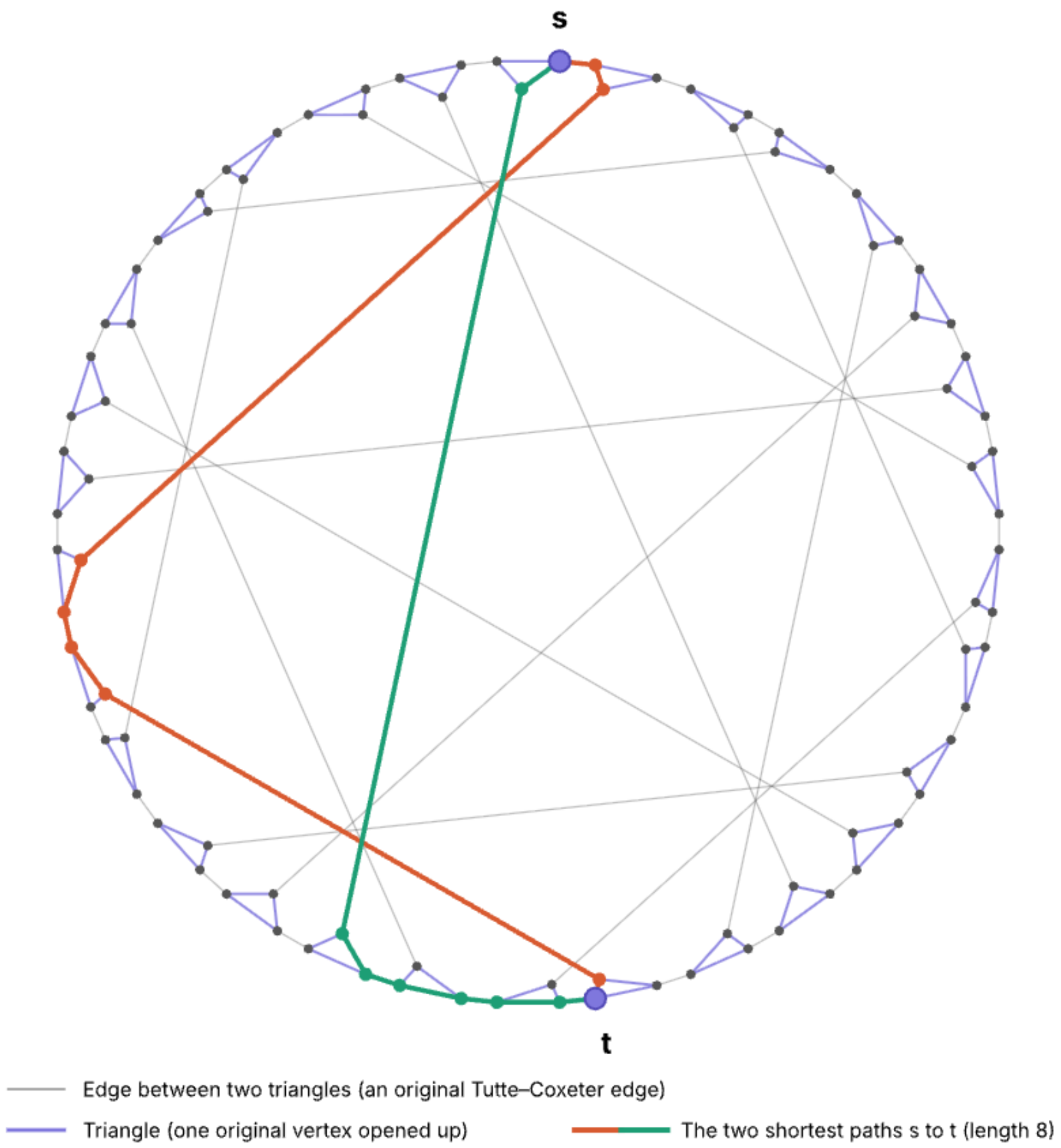

Fig. 5. The Truncated Tutte-Coxeter Graph

The principal cases are:

- *Geodetic graphs*: $K = 1$.
- *Bigeodetic graphs*: $K = 2$.
- *Trigeodetic graphs*: $K = 3$.

The diameter of $G$ is

$$D = \max_{u,v \in G} d(u, v).$$

## 2.2. Geodesic multiplicity and distance distributions

For a fixed vertex $u$, define the distance layers $\Gamma_i(u) = \{v \in V(G): d(u, v) = i\}$. In a connected graph of diameter $D$, these layers partition the vertex set:

$$V(G) = \bigcup_{i=0}^{D} \Gamma_i(u).$$

If $v \in \Gamma_i(u)$, the number of geodesics from $u$ to $v$ can be determined recursively by considering the neighbours of $v$, $N(v)$, in the preceding distance layer. Let $c(u, v) = |N(v) \cap \Gamma_{i-1}(u)|$. Every neighbour of $v$ in $\Gamma_{i-1}(u)$ extends a geodesic from $u$ to $v$. Therefore

$$\sigma(u, v) = \sum_{w \in N(v) \cap \Gamma_{i-1}(u)} \sigma(u, w).$$

This identity is fundamental to the constructions discussed in this paper.

## 2.3. Distance-regularity

A connected graph $G$ of diameter $D$ is distance-regular if, for any vertices $u, v$ with $d(u, v) = i$, the numbers

$$c_i = |N(v) \cap \Gamma_{i-1}(u)|, \quad a_i = |N(v) \cap \Gamma_i(u)|, \quad b_i = |N(v) \cap \Gamma_{i+1}(u)|$$

depend only on $i$, not on the particular pair $u, v$. For a regular graph of degree $k$, $c_i + a_i + b_i = k$. The graph is described by its intersection array $\{b_0, b_1, \ldots, b_{D-1};\ c_1, c_2, \ldots, c_D\}$.

Distance-regularity determines the number of geodesics between vertices at a given distance. The following theorem was established in [2].

**Theorem 2.1.** (*Geodesic multiplicity in distance-regular graphs*)
*Let $G$ be a distance-regular graph with intersection numbers $c_1, c_2, \ldots, c_D$. For any two vertices $u, v$ at distance $i$, the number of geodesics joining them is*

$$\sigma(u, v) = \prod_{j=1}^{i} c_j.$$

*In particular, a distance-regular graph is $K$-geodetic if and only if*

$$\prod_{j=1}^{i} c_j \leq K \text{ , for every } 1 \leq i \leq D.$$

*This condition is especially useful because it replaces the examination of all pairs of vertices by a finite sequence of intersection numbers.* □

### 2.4. Combinatorial designs and incidence graphs

Given a BIBD $\mathcal{D} = (X, \mathcal{B})$, its incidence graph (or Levi graph) [2] has vertex set $X \cup \mathcal{B}$, where a point $x \in X$ is adjacent to a block $B \in \mathcal{B}$ precisely when $x \in B$. This graph is bipartite and biregular, with point vertices of degree $r$ and block vertices of degree $k$. For any two distinct points $x, y \in X$, the number of common neighbours is equal to $\lambda$, so $|N(x) \cap N(y)| = \lambda$. Consequently, pairs of points at distance two have exactly $\lambda$ geodesics in the incidence graph.

Determining the number of geodesics at longer distances requires additional structural information; in particular, the number of geodesics between a point and a block, or between two blocks, cannot generally be determined from $\lambda$ alone. Therefore, it is essential to distinguish between a distance-regular construction and the two design-based constructions (namely, the incidence graph construction and the modified BIBD construction, as described in [2]).

## 3. The Tutte 12-cage: a distance-regular trigeodetic graph of diameter six

### 3.1. Incidence-geometric construction

The Tutte 12-cage is a cubic graph $G$ with $|V(G)| = 126$, $|E(G)| = 189$, minimum degree $\delta(G) = 3$, vertex-connectivity $\kappa(G) = 3$, diameter $D = 6$, and girth $\mathrm{g} = 12$. It arises as the incidence graph of the generalized hexagon $GH(2,2)$, which consists of 63 points and 63 lines.

Recall that a generalized hexagon of order $(s, t)$ is an incidence structure in which every line is incident with $s + 1$ points, every point is incident with $t + 1$ lines, and the corresponding incidence graph has diameter 6 and girth 12. When $s = t = 2$, every point and every line is incident with 3 elements, so every vertex in the incidence graph has degree 3. Moreover, the number of points and the number of lines are each given by

$$(2 + 1)(2^2 \cdot 2^2 + 2 \cdot 2 + 1) = 63.$$

Consequently, the incidence graph $G$ has $63 + 63 = 126$ vertices, and as a distance-regular graph its intersection array is

$$\{3, 2, 2, 2, 2, 2; 1, 1, 1, 1, 1, 3\}.$$

### 3.2. Geodesic multiplicities

The intersection numbers are

$$b_0 = 3, \quad b_1 = b_2 = b_3 = b_4 = b_5 = 2,$$

while

$$c_1 = c_2 = c_3 = c_4 = c_5 = 1, \quad c_6 = 3.$$

Applying Theorem 2.1 gives the following results.

Table 1. Intersection numbers
$c_i$ and geodesic multiplicities by distance $i$ in the Tutte 12-cage ($D = 6$).

| Distance $i$ | $c_i$ | Number of geodesics |
|---|---|---|
| 1 | 1 | 1 |
| 2 | 1 | 1 |
| 3 | 1 | 1 |
| 4 | 1 | 1 |
| 5 | 1 | 1 |
| 6 | 3 | 3 |

Thus, every pair of vertices at distance at most five has exactly one geodesic, whereas every pair at distance six has exactly 3 geodesics. This proves that the Tutte 12-cage is trigeodetic.

**Theorem 3.1.** *The Tutte 12-cage is distance-regular and trigeodetic of diameter 6.*

*Proof.* The incidence graph of $GH(2,2)$ is distance-regular with intersection array

$$\{3, 2, 2, 2, 2, 2; 1, 1, 1, 1, 1, 3\}.$$

By Theorem 2.1, the number of geodesics between vertices at distance $i$ is the product of the first $i$ intersection numbers $c_j$. For $1 \leq i \leq 5$,

$$\sigma_i = \prod_{j=1}^{i} 1 = 1.$$

For $i = 6$, $\sigma_6 = 1 \cdot 1 \cdot 1 \cdot 1 \cdot 1 \cdot 3 = 3$. Therefore,

$$\max_{u,v \in V(G)} \sigma(u, v) = 3.$$

Consequently, the graph is trigeodetic of diameter 6. □

### 3.3. Distance distribution

The intersection array also determines the number of vertices in each distance layer. For a distance-regular graph,

$$|\Gamma_{i+1}(u)| = |\Gamma_i(u)| \frac{b_i}{c_{i+1}}.$$

Taking an arbitrary vertex $u$, we obtain

$$|\Gamma_0(u)| = 1, |\Gamma_1(u)| = 3, |\Gamma_2(u)| = 3 \cdot \frac{2}{1} = 6, |\Gamma_3(u)| = 6 \cdot \frac{2}{1} = 12, |\Gamma_4(u)| = 12 \cdot \frac{2}{1} = 24,$$

$$|\Gamma_5(u)| = 24 \cdot \frac{2}{1} = 48, |\Gamma_6(u)| = 48 \cdot \frac{2}{3} = 32.$$

Consequently, the distance distribution is $1, 3, 6, 12, 24, 48, 32$. The sum is

$$1 + 3 + 6 + 12 + 24 + 48 + 32 = 126.$$

Thus, every vertex has 32 vertices at distance 6. Each of these 32 has three neighbours in the fifth distance layer. Therefore, the number of edges between the $5^{th}$ and $6^{th}$ layer is $32 \cdot 3 = 96$. These 96 edges account for the three geodesics to each of the 32 vertices in the final distance layer.

### 3.4. The role of girth

The girth condition gives an additional explanation for the uniqueness of shortest paths at distances up to five. Suppose two distinct shortest paths of length at most five joined the same pair of vertices. Their union would contain a cycle of length at most ten. This contradicts $\mathrm{g}(G) = 12$. Hence, every pair at distance at most five has a unique shortest path. At distance six, the girth argument no longer guarantees uniqueness. The intersection array supplies the missing information and establishes that exactly three geodesics exist. This illustrates the complementary roles of girth and distance-regularity:

- girth controls the appearance of short cycles;
- distance-regularity controls the number of predecessors at every distance;
- together, they determine the maximum geodesic multiplicity.

### 3.5. Distance-regularity versus distance-transitivity

The Tutte 12-cage is distance-regular but not distance-transitive. Its automorphism group does not act transitively on vertices. In fact, it is a semisymmetric graph: it is regular and edge-transitive but not vertex-transitive. This distinction is important for combinatorial constructions. Distance-regularity does not require all vertices to be equivalent under automorphisms. It requires only that the intersection numbers depend on distance. Thus, even when an incidence structure has different point and line types, its incidence graph may still be distance-regular.

## 4. The flag graph $\mathbf{Flag}\big(\boldsymbol{GQ}(\mathbf{2},\mathbf{2})\big)$: a non-distance-regular trigeodetic construction

### 4.1. The underlying generalized quadrangle

The generalized quadrangle $GQ(2,2)$, also called the doily, is an incidence structure with parameters $(s,t) = (2,2)$. It contains 15 points and 15 lines, with three points on every line and three lines through every point. Its point-line incidence graph has 30 vertices and 45 edges. A useful algebraic description employs the nonzero vectors of the four-dimensional vector space $V = \mathbb{F}_2^4$. The 15 nonzero vectors represent points. A line is represented by a triple $\{\boldsymbol{u}, \boldsymbol{v}, \boldsymbol{u} + \boldsymbol{v}\}$, where $\boldsymbol{u}, \boldsymbol{v}$ are distinct nonzero vectors satisfying the symplectic condition

$$x_1y_2 + x_2y_1 + x_3y_4 + x_4y_3 = 0$$

The resulting incidence geometry is the classical generalized quadrangle $GQ(2,2)$.

## 4.2. The 60-vertex construction

The graph is denoted by $F = \text{Flag}(GQ(2,2))$. Its reported parameters are $|V(F)| = 60$, $\delta(F) = \kappa(F) = 3$, $\text{diam}(F) = 6$. Counting all $60^2 = 3{,}600$ ordered vertex pairs, including the 60 diagonal pairs $(v, v)$, each joined by a single trivial geodesic of length 0, gives:

Table 2. Ordered-pair geodesic multiplicity distribution in $\text{Flag}(GQ(2,2))$ (all $60^2 = 3{,}600$ ordered pairs, including the 60 diagonal pairs).

| Geodesic multiplicity | Ordered pairs |
| --- | --- |
| One geodesic (incl. 60 diagonal pairs) | 2,760 |
| Two geodesics | 720 |
| Three geodesics | 120 |
| Total | 3,600 |

Subtracting the 60 diagonal pairs leaves 2,700 nontrivial ordered pairs with a unique geodesic. Dividing each nontrivial ordered-pair count by 2 yields the unordered-pair counts across all $\binom{60}{2} = 1{,}770$ distinct vertex pairs (matching the Table 5).

Table 3. Nontrivial unordered-pair geodesic multiplicity distribution in $\text{Flag}(GQ(2,2))$ ($\binom{60}{2} = 1{,}770$ distinct vertex pairs).

| Geodesic multiplicity | Unordered pairs |
| --- | --- |
| One geodesic | 1,350 |
| Two geodesics | 360 |
| Three geodesics | 60 |

The reported data establish that the graph is trigeodetic, provided the stated pair counts are correct for its adjacency relation.

## 4.3. Failure of distance-regularity

The defining property of a distance-regular graph is that the number of neighbours of a vertex in each distance layer depends only on the distance between the two vertices. For adjacent vertices $u, v$, the relevant parameters are

$$c_1 = |N(v) \cap \Gamma_0(u)|, \quad a_1 = |N(v) \cap \Gamma_1(u)|, \quad b_1 = |N(v) \cap \Gamma_2(u)|$$

Because $u, v$ are adjacent, $c_1 = 1$. If the graph is cubic, then $a_1 + b_1 = 2$. The supplied computations report two types of adjacent pairs:

$$(c_1, a_1, b_1) = (1, 0, 2) \quad \text{and} \quad (c_1, a_1, b_1) = (1, 1, 1).$$

These two triples cannot occur in a distance-regular graph at the same distance. The first type has no common-neighbour contribution within the first distance layer, whereas the second has one. Therefore, the graph is not distance-regular.

**Theorem 4.1.** *The 60-vertex construction is not distance-regular.*

*Proof.* Suppose that $F$ were distance-regular. Since $F$ is connected and cubic, all adjacent vertex pairs would have the same intersection numbers $c_1, a_1, b_1$. However, the reported computations identify adjacent pairs with two different intersection triples: $(1, 0, 2)$ and $(1, 1, 1)$. Consequently, $a_1$ and $b_1$ are not constant across all adjacent pairs. This contradicts the definition of distance-regularity. Hence $F$ is not distance-regular. □

### 4.4. Variation in geodesic multiplicity

The reported distance-six data are particularly significant. Among ordered pairs at distance six, the number of shortest paths is not constant: $\sigma(u, v) = 2$ or $\sigma(u, v) = 3$. This differs fundamentally from the Tutte 12-cage. For the Tutte 12-cage, $d(u, v) = 6 \Longrightarrow \sigma(u, v) = 3$. For the supplied flag construction, distance alone does not determine geodesic multiplicity. Therefore, the flag construction demonstrates that trigeodeticity does not require distance-regularity. It also suggests a second approach to constructing large-diameter trigeodetic graphs: instead of imposing a uniform intersection array, one can permit different local incidence configurations while maintaining a global upper bound on geodesic multiplicity.

**Qualification concerning reproducibility.** The numerical and intersection-triple arguments above use the computational data supplied for the 60-vertex graph. The 15-point, 15-line description of $GQ(2, 2)$ alone does not uniquely specify a 60-vertex graph. A complete independent proof of the pair counts and connectivity therefore requires the exact 60-vertex adjacency rule or adjacency matrix. This is a distinction between proving the stated consequences and independently reconstructing the underlying graph.

## 5. Generalized Constructions

### 5.1. Generalized polygons

A generalized $n$-gon of order $(q, q)$ has $q + 1$ points on each line and $q + 1$ lines through each point. Its incidence (Levi) graph $\Lambda$ is bipartite and $(q + 1)$-regular, has diameter $n$ and girth $2n$. The cases used here are $PG(2, q)$ ($n = 3$), the symplectic generalized quadrangle $W(q)$ ($n = 4$), and the split Cayley generalized hexagon $H(q)$ ($n = 6$), for prime powers $q$. The Feit–Higman theorem restricts finite thick generalized polygons to $n = 3, 4, 6$. Put $r = q + 1$. In $\Lambda$, vertices at distance $d < n$ have a unique geodesic since two such geodesics would form a cycle of length at most $2d < 2n$. Opposite vertices at distance $n$ have exactly $r$ geodesics, one beginning through each neighbour of the first vertex. These incidence graphs are distance-regular, with intersection array $\{r, q, \ldots, q; 1, \ldots, 1, r\}$.

## 5.2. Full truncation

### 5.2.1. Definition

A dart of $\Lambda$ is an ordered pair $(v, x)$ with $vx \in E(\Lambda)$. The truncation $T(\Lambda)$ has all darts as vertices. For each $v$, the darts $(v, x)$, $x \in N(v)$, form a clique; for each edge $vx$, add a connector joining $(v, x)$ to $(x, v)$. Thus, each original vertex is replaced by a clique, and each original edge gives one connector. Equivalently, $T(\Lambda)$ is the line graph of the subdivision of $\Lambda$. A dart has $\delta_\Lambda(v) - 1$ clique neighbours and one connector neighbour. Hence $T(\Lambda)$ is $r$-regular when $\Lambda$ is $r$-regular, and $|V(T(\Lambda))| = 2|E(\Lambda)|$.

### 5.2.2. Exact shortest path formula

For a simple path $P = (u = v_0, v_1, \ldots, v_k = w)$ and darts $p = (u, x)$, $q = (w, y)$, define $\varepsilon(P) = [x \neq v_1] + [y \neq v_{k-1}]$ and $\ell(P) = 2k - 1 + \varepsilon(P)$. The two indicator terms record whether the selected endpoint darts match the first and last edges of $P$.

**Theorem 5.1.** (*Shortest paths under truncation*) *For* $p = (u, x)$, $q = (w, y)$, $u \neq w$, *the distance* $d_T(p, q)$ *is the minimum of* $\ell(P)$ *over simple* $u - w$ *paths* $P$ *in* $\Lambda$. *The shortest* $p - q$ *paths in* $T(\Lambda)$ *are in bijection with the paths attaining this minimum.*

*Proof.* A path $P$ lifts to $T(\Lambda)$ by using one connector for each edge, one clique edge at each interior vertex, and an endpoint clique edge precisely when the selected dart does not match the first or last edge. The lift has length $2k - 1 + \varepsilon(P)$. Conversely, a shortest path in $T(\Lambda)$ cannot use two consecutive clique edges since a clique would shortcut them, or two consecutive connector edges since connectors form a matching. It cannot visit a cluster twice since the two darts in that cluster could be joined directly. Its sequence of clusters therefore determines a simple path $P$ in $\Lambda$, and its length is $\ell(P)$. These constructions are inverse. □

When $\Lambda$ is bipartite, only geodesics of $\Lambda$ can minimize $\ell(P)$: any path at least two edges longer than a geodesic has a strictly larger lifted cost. Thus, the endpoint mismatch selects which base geodesics survive as shortest paths.

### 5.2.3. Multiplicity and connectivity

Call a bipartite graph end-separated if, for every pair $u, w$, distinct geodesics have distinct second vertices and distinct penultimate vertices. Write these as $a_i$ and $b_i$ for geodesic $P_i$.

**Theorem 5.2.** (*Multiplicity rule*) *Let* $\Lambda$ *be bipartite and end-separated, and let* $p = (u, x)$, $q = (w, y)$. *If* $x = a_i$ *and* $y = b_i$ *for the same* $i$, *then* $\sigma_T(p, q) = 1$. *If* $x$ *is one of the* $a_i$ *or* $y$ *is one of the* $b_i$, *but not the preceding case, then* $\sigma_T(p, q)$ *is one or two. If* $x$ *is no* $a_i$ and $y$ *is no* $b_i$, *then* $\sigma_T(p, q) = \sigma_\Lambda(u, w)$.

*Proof.* By Theorem 5.1, the lifted geodesic $P_i$ has endpoint mismatch $[x \neq a_i] + [y \neq b_i]$. In the first case exactly one path has mismatch zero. In the second, no path has mismatch zero, and at most one path matches the first endpoint and at most one matches the last endpoint; these matches are distinct. In the third, every base geodesic has mismatch two, so all of them lift to shortest paths. □

**Theorem 5.3.** (*Connectivity*) *For every connected* $\Lambda$ *with minimum degree at least two*,

$$\kappa(T(\Lambda)) \geq \lambda(\Lambda),$$

*where* $\lambda(\Lambda)$ *is the edge-connectivity*.

*Proof.* Let $S$ be a set of fewer than $\lambda(\Lambda)$ vertices of $T(\Lambda)$. Each deleted dart breaks at most one original edge, so fewer than $\lambda(\Lambda)$ edges are broken in $\Lambda$. Deleting those edges leaves $\Lambda$ connected. No cluster is entirely deleted, since each has at least $\delta(\Lambda) \geq \lambda(\Lambda)$ darts. Along a path in $\Lambda$ avoiding broken edges, all connectors survive, and the incoming and outgoing darts at each interior cluster are adjacent. Thus, $T(\Lambda) - S$ remains connected. □

### 5.3. Generalized polygons give bigeodetic graphs

**Theorem 5.4.** (*Main full-truncation theorem*) *Let* $\Lambda$ *be the incidence graph of a generalized* $n$*-gon of order* $(q, q)$, $q \geq 2$, *and put* $r = q + 1$. *Then* $T(\Lambda)$ *is* $r$*-regular*, $r$*-connected*, *bigeodetic*, *and has diameter* $2n$. *Its order is* $2(q + 1)(q^n - 1)/(q - 1)$. *For every opposite pair* $\{u, w\}$ *of* $\Lambda$, *exactly* $r(r - 1)$ *pairs of darts over* $u, w$ *have two shortest paths*; *all other pairs in* $T(\Lambda)$ *have a unique shortest path*. *The total number of unordered pairs with two shortest paths is*

$$q^n(q + 1)(q^n - 1)/(q - 1).$$

*Proof.* The incidence graph $\Lambda$ is bipartite and end-separated. Pairs at distance below $n$ have one geodesic; opposite pairs have $r$ geodesics whose first and last vertices range over the full neighbourhoods. Theorem 5.2 gives at most two lifted geodesics. For an opposite pair, $r$ of the $r^2$ dart pairs match the same base geodesic at both ends and have one lift; the remaining $r(r - 1)$ pairs match different geodesics and have two lifts. These latter pairs have distance $2n$, and all other pairs have distance at most $2n$. Regularity follows from the dart degree count; $r$-connectivity follows from Theorem 5.3 and $\lambda(\Lambda) = r$. Since $n \in \{3, 4, 6\}$, each bipartition class has $(q^n - 1)/(q - 1)$ vertices, so $|V(T(\Lambda))| = 2|E(\Lambda)| = 2(q + 1)(q^n - 1)/(q - 1)$. There are $(q^n - 1)q^{n-1}/(q - 1)$ unordered opposite pairs, each contributing $q(q + 1)$ two-geodesic dart pairs. Multiplication gives the stated total $q^n(q + 1)(q^n - 1)/(q - 1)$. □

By the Feit–Higman theorem, thick generalized $n$-gons of order $(q, q)$, $q \geq 2$, exist only for $n = 3, 4, 6$. Consequently, for every prime power $q$, there are three corresponding base incidence graphs $\Lambda$ of diameters $3, 4, 6$ (for $q = 2$, these are the Heawood graph, the Tutte–Coxeter graph, and the Tutte 12-cage). Applying the full truncation $T(\Lambda)$, which replaces each vertex of degree $q + 1$ with a clique $\mathcal{K}_{q+1}$ (a triangle when $q = 2$), transforms each of these three graphs into a $(q + 1)$-regular, $(q + 1)$-connected bigeodetic block of diameter $2n \in \{6, 8, 12\}$, yielding three infinite families of such graphs.

Table 4. Parameters and two-geodesic unordered-pair counts for full truncations $T(\Lambda)$ of cubic generalized $n$-gon incidence graphs ($q = 2, n \in \{3, 4, 6\}$).

| Base incidence graph ($\boldsymbol{q = 2}$) | Truncation | Vertices | Degree ($= \boldsymbol{\kappa}$) | Diameter | Pairs $\boldsymbol{\sigma = 2}$ |
| --- | --- | --- | --- | --- | --- |
| Heawood graph | $T$(Heawood) | 42 | 3 | 6 | 168 |
| Tutte–Coxeter graph | $T$(Tutte–Coxeter) | 90 | 3 | 8 | 720 |
| Tutte 12-cage | $T$(Tutte 12-cage) | 378 | 3 | 12 | 12,096 |

**Example.** The Tutte 12-cage has 126 vertices and 189 edges (Fig. 1). Replacing each vertex by a triangle gives $T$(Tutte 12-cage), with 378 vertices and 567 edges. It is cubic, 3-connected, bigeodetic, and has diameter 12 (Fig. 3). Exactly 12,096 unordered pairs have two shortest paths; the remaining 59,157 pairs have a unique shortest path.

## 6. Partial truncation and trigeodetic flag graphs

### 6.1. Construction and theorem

Let $\Lambda$ be a bipartite incidence graph with point class $\mathcal{P}$ and line class $\mathcal{L}$. Partial truncation at $\mathcal{L}$ replaces each line $L$ by a clique on its incident flags $(p, L)$, while retaining each point $p$ as a single vertex joined to its incident flags. The resulting flag graph has vertices the points and flags; a point is adjacent to its incident flags, and flags on the same line are pairwise adjacent.

**Theorem 6.1** (*Flag graphs of generalized quadrangles and hexagons*) *For the incidence graph of a generalized* $n$*-gon of order* $(q, q)$, *partial truncation of the line class gives, for* $n = 4$ or $n = 6$, *a flag graph of diameter* $3n/2$. *Opposite points have* $q + 1$ *shortest paths; certain unmatched flag pairs over opposite lines have two; all other pairs have one. In particular, for* $q = 2$, $\mathrm{Flag}(GQ(2,2))$ *and* $\mathrm{Flag}(H(2))$ *are exactly trigeodetic, cubic,* 3*-connected graphs of diameters* 6 *and* 9.

*Proof.* Let $\Lambda$ be the bipartite incidence graph of a generalized $n$-gon of order $(q, q)$ with point class $\mathcal{P}$, line class $\mathcal{L}$, diameter $n$, girth $2n$, and degree $r = q + 1$, where $n \in \{4, 6\}$. Write $F$ for the flag graph obtained by partial truncation at $\mathcal{L}$. Each line $L \in \mathcal{L}$ is replaced by an $r$-clique $C_L$ whose vertices are the flags $(p, L)$ with $p \in L$, while each point $p \in \mathcal{P}$ remains a single vertex joined to the $r$ flags $(p, L)$ with $p \in L$.

(*Regularity*) Each point vertex $p \in \mathcal{P}$ is adjacent to its $r$ incident flags, so $d_F(p) = r$. Each flag $(p, L)$ is adjacent to the unique point $p$ and to the $r - 1$ other flags in $C_L$, so

$$d_F(p, L) = 1 + (r - 1) = r .$$

Thus, $F$ is $(q + 1)$-regular.

(*Exact lifted path length*) Assign each vertex $u \in V(F)$ its base vertex $\pi(u) \in V(\Lambda)$ by setting $\pi(p) = p$ for $p \in \mathcal{P}$ and $\pi(p, L) = L$ for a flag $(p, L)$. A simple path $P = (v_0, v_1, \ldots, v_k)$ in $\Lambda$ alternates between $\mathcal{P}$ and $\mathcal{L}$. Every interior line vertex $v_j \in \mathcal{L}$ $(0 < j < k)$ is entered through flag $(v_{j-1}, v_j)$ and exited through flag $(v_{j+1}, v_j)$, contributing one clique edge in $C_{v_j}$; every interior point vertex $v_j \in \mathcal{P}$ is traversed without an extra edge; and every base edge of path $P$ contributes one point-flag edge. For endpoints $u, w \in V(F)$ with $\pi(u) = v_0 \neq v_k = \pi(w)$, define the endpoint mismatch

$$\varepsilon_F(P) = [u \in C_{v_0} \text{ and } u \neq (v_1, v_0)] + [w \in C_{v_k} \text{ and } w \neq (v_{k-1}, v_k)],$$

where the expression in square brackets equals 1 when the condition holds and 0 otherwise. Letting $m(P)$ be the number of interior vertices of $P$ in $\mathcal{L}$, lifting $P$ to $F$ yields a path of length

$$\ell_F(P) = k + m(P) + \varepsilon_F(P).$$

Conversely, no shortest path in $F$ can use two consecutive clique edges inside the same $C_L$ (since $C_L$ is a clique and a single edge shortcuts them) or revisit any base cluster $\pi^{-1}(v)$ (since two flags in $C_L$ are adjacent and a point cluster has size 1). Projecting via $\pi$ therefore produces a simple path $P$ in $\Lambda$ of length $\ell_F(P)$, establishing a bijection between shortest $u - w$ paths in $F$ and simple $\pi(u) - \pi(w)$ paths $P$ in $\Lambda$ minimizing $\ell_F(P)$.

(*Geodesic multiplicity and diameter*) Because $\Lambda$ is bipartite, any non-geodesic simple path between $v_0$ and $v_k$ has length at least $d_\Lambda(v_0, v_k) + 2$, which increases $k$ by at least 2 and $m(P)$ by at least 1, raising $k + m(P)$ by at least 3 while $\varepsilon_F(P) \leq 2$. Hence only base geodesics in $\Lambda$ can minimize $\ell_F(P)$. Moreover, since $\mathrm{g}(\Lambda) = 2n$, pairs in $\Lambda$ at distance below $n$ have a unique geodesic, while opposite pairs at distance $n$ have $r = q + 1$ geodesics whose second vertices range over all $r$ neighbours of $v_0$ and whose penultimate vertices range over all $r$ neighbours of $v_k$ (so $\Lambda$ is end-separated). Because $n \in \{4, 6\}$ is even, opposite vertices lie in the same bipartition class:

1. *Point–point pairs* $(u = p, w = p' \in \mathcal{P})$: Here $\varepsilon_F(P) = 0$ for every base geodesic $P$, and for $d_\Lambda(p, p') = k$ even we have $m(P) = k/2$. Thus, $d_F(p, p') = 3k/2 \leq 3n/2$, with equality when $p$ and $p'$ are opposite $(k = n)$, where all $r = q + 1$ base geodesics lift to give $\sigma_F(p, p') = q + 1$. For $k < n$, the base geodesic is unique, so $\sigma_F(p, p') = 1$.

2. *Point–flag pairs* $(u = p \in \mathcal{P}, w = (x, L) \in C_L)$: Here $d_\Lambda(p, L) = k$ is odd, so

   $$m(P) = \frac{k-1}{2} \text{ and } \ell_F(P) = \frac{3k-1}{2} + [x \neq v_{k-1}] \leq \frac{3n-1}{2} < \frac{3n}{2}$$

   (since $k \leq n - 1$). For $k < n$, the base geodesic is unique, giving $\sigma_F(u, w) = 1$.

3. *Flag–flag pairs* $(u = (x, L) \in C_L, w = (y, L') \in C_{L'})$: If $L = L'$, then $d_F(u, w) = 1$ and $\sigma_F(u, w) = 1$. If $L \neq L'$, then $d_\Lambda(L, L') = k$ is even and $m(P) = (k - 2)/2$, so

   $$\ell_F(P) = \frac{3k}{2} - 1 + \varepsilon_F(P).$$

   For $k < n$, the base geodesic is unique and $\sigma_F(u, w) = 1$. For opposite lines $(k = n)$, end-separation ensures that at most one base geodesic matches $x = v_1$ and at most one matches $y = v_{n-1}$: if both match the same geodesic, $\varepsilon_F = 0$ uniquely ($d_F = \frac{3n}{2} - 1$, $\sigma_F = 1$); if only one endpoint matches a geodesic (or the two endpoints match distinct geodesics), the minimum mismatch is $\varepsilon_F = 1$, attained by one or two geodesics respectively ($d_F = 3n/2$, $\sigma_F \in \{1,2\}$); and if neither endpoint matches any base geodesic, all $r$ geodesics have $\varepsilon_F = 2$ ($d_F = \frac{3n}{2} + 1$ cannot occur since $r = q + 1$ exhausts all $q + 1$ neighbours of $L$ and $L'$).

Combining all three cases shows that $\mathrm{diam}(F) = 3n/2$ and that the maximum geodesic multiplicity is $q + 1$, attained by opposite point pairs.

(*Vertex-connectivity*) Let $S \subset V(F)$ satisfy $|S| < r$. Each deleted point $p \in S \cap \mathcal{P}$ removes one vertex of $\mathcal{P}$, and each deleted flag $(p, L) \in S \setminus \mathcal{P}$ breaks at most one incidence edge $pL$ of $\Lambda$. In total, fewer than $r$ elements (vertices in $\mathcal{P}$ and edges of $\Lambda$) are affected; because $\Lambda$ is the incidence graph of a thick generalized $n$-gon of order $(q, q)$, its edge-connectivity is $\lambda(\Lambda) = r$ and every line cluster $C_L$ has size $r > |S|$, so no clique $C_L$ is completely removed. Any two surviving vertices of $F$ can therefore be joined by lifting a path in $\Lambda$ that avoids the broken incidences, traversing surviving cliques $C_L$ at interior lines. Hence $F - S$ is connected, so $\kappa(F) \geq r = q + 1$, and regularity forces $\kappa(F) = q + 1$.

Setting $q = 2$ gives $r = 3$, so $\mathrm{Flag}(GQ(2,2))$ ($n = 4$) and $\mathrm{Flag}(H(2))$ ($n = 6$) are strictly trigeodetic, cubic, 3-connected graphs of diameters 6 and 9, respectively. □

Table 5. Parameters and unordered-pair geodesic multiplicity counts for cubic flag graphs obtained by partial truncation of the line class ($q = 2, n \in \{4,6\}$).

| Flag graph | Vertices | Degree ($= \kappa$) | Diameter | Pairs $\sigma = 1$ | Pairs $\sigma = 2$ | Pairs $\sigma = 3$ |
| --- | --- | --- | --- | --- | --- | --- |
| $\mathrm{Flag}(GQ(2,2))$ | 60 | 3 | 6 | 1,350 | 360 | 60 |
| $\mathrm{Flag}(H(2))$ | 252 | 3 | 9 | 24,570 | 6,048 | 1,008 |

To construct $\mathrm{Flag}(H(2))$, we begin with the bipartite incidence graph $\Lambda$ of the split Cayley hexagon $H(2)$, a generalized 6-gon of order $(2,2)$, which is precisely the Tutte 12-cage. This base incidence graph consists of 63 points in $\mathcal{P}$ and 63 lines in $\mathcal{L}$, where every point is incident with $q + 1 = 3$ lines and every line is incident with $q + 1 = 3$ points, yielding $63 \cdot 3 = 189$ incident point-line pairs (flags). Applying partial truncation at $\mathcal{L}$, each of the 63 lines is replaced by a 3-clique ($\mathcal{K}_3$) on its three incident flags, while all 63 points in $\mathcal{P}$ are retained as single vertices connected to their three respective incident flags. This yields a 3-regular (cubic) flag graph on $63 + 189 = 252$ vertices with diameter $3(6)/2 = 9$. For $\mathrm{Flag}(H(2))$, the corresponding unordered pair counts are 24,570 (unique geodesic, $\sigma = 1$), 6,048 (two geodesics, $\sigma = 2$), and 1,008 (three geodesics, $\sigma = 3$), which sum to $24{,}570 + 6{,}048 + 1{,}008 = 31{,}626 = \binom{252}{2}$, confirming that $\mathrm{Flag}(H(2))$ is likewise *exactly trigeodetic*.

Consider two points $p, q \in \mathcal{P}$ that are opposite in the base incidence graph $\Lambda$ at distance 6, joined by 3 distinct geodesics. In $\mathrm{Flag}(H(2))$, the same pair $p, q$ lies at distance 9, connected by three geodesics, each passing through 3 triangles (one for each line along the original path) and traversing their incident flags (Fig. 6).

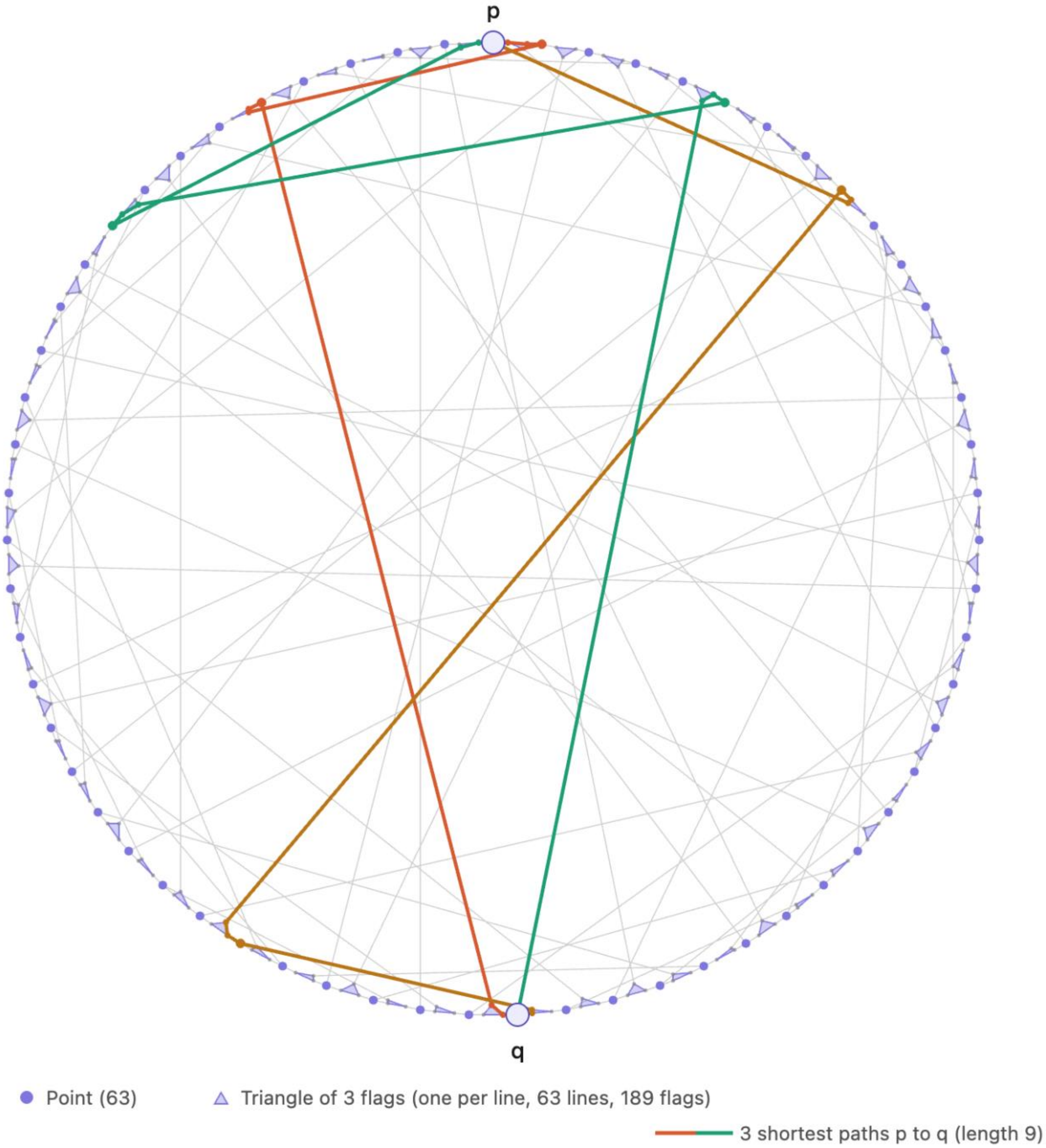

Fig. 6. The $\mathrm{Flag}(H(2))$

### 6.2. The symmetric design 2-(15, 7, 3)

Let the 15 points be the duads (2-element subsets) of $\{1, \ldots, 6\}$. For each duad $x$, define a block $B_x$ consisting of $x$ itself together with all duads disjoint from $x$:

$$B_x = \{x\} \cup \{y : y \cap x = \emptyset\}.$$

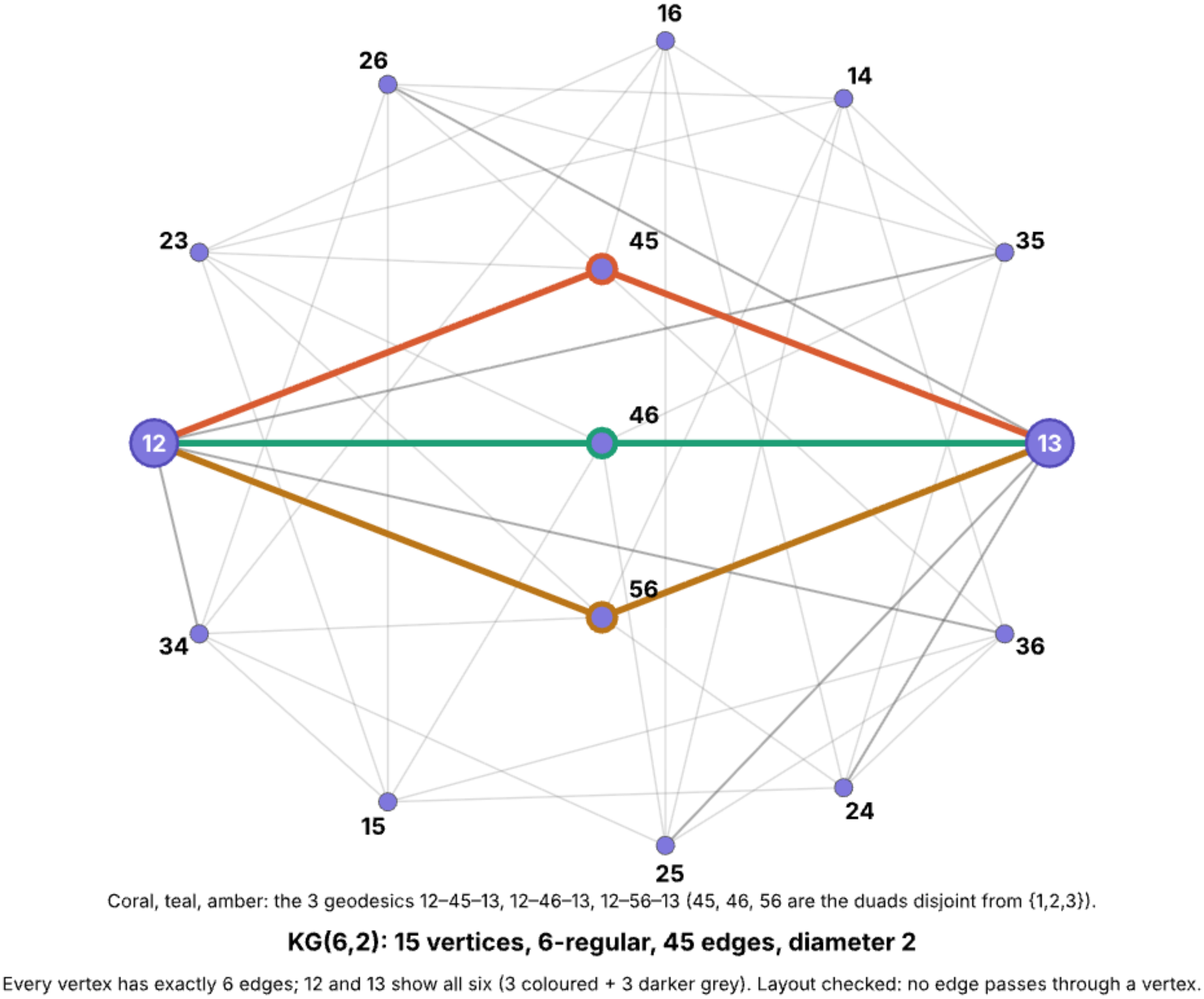

Fig. 7. The Kneser Graph $\mathrm{KG}(6,2)$

The 15 blocks form a symmetric 2-(15, 7, 3) design. Because the disjointness relation is symmetric and each duad belongs to its own block, the incidence matrix $N$ is symmetric with 1s along its main diagonal. Algebraically, this means that the map $x \mapsto B_x$ defines a *polarity* of the design in which every point is *absolute* (incident with its own polar block).

Removing the diagonal entries gives $A = N - I$, which is the adjacency matrix of the Kneser graph $\mathrm{KG}(6,2)$ (where $n = 6$ is the size of the base set and $r = 2$ is the subset size). This graph is a trigeodetic strongly regular one with parameters $(15, 6, 1, 3)$. The diameter is 2, the 45 adjacent vertices have one geodesic (the edge itself), and the other 60 pairs (duads sharing one element) are at distance 2 (each has exactly 3 geodesics) (Fig. 7).

The 15 triangles in $\mathrm{KG}(6,2)$ correspond to *synthemes*, partitions of $\{1, \ldots, 6\}$ into three pairwise disjoint duads. Taking the 15 duads as points and these 15 synthemes as lines of size 3 yield the generalized quadrangle $GQ(2,2)$. Consequently, the 60-vertex flag graph of $GQ(2,2)$ can be recovered directly from the symmetric design and its polarity. Note the distinction between the two incidence structures: the design’s blocks have size 7, whereas the lines of $GQ(2,2)$ have size 3, arising from the polarity and its triangles rather than the blocks themselves. By contrast, the ordinary flag graph of the 2-$(15,7,3)$ design (that is, its modified BIBD construction in [1]) is a distinct $120$-vertex, $7$-regular, trigeodetic graph.

## 7. Comparison with classical geodetic and bigeodetic constructions

### 7.1. The geodetic case: $\lambda = 1$

A projective plane of order $q$ is a symmetric BIBD with parameters

$$(v, b, r, k, \lambda) = (q^2 + q + 1, q^2 + q + 1, q + 1, q + 1, 1).$$

Its bipartite incidence (Levi) graph is $(q + 1)$-regular, has girth 6 and diameter 3, and is distance-regular with intersection array $\{q + 1, q, q; 1, 1, q + 1\}$. The geodesic multiplicities at distances 1, 2, and 3 are therefore 1, 1, and $q + 1$, so the incidence graph is never geodetic: it is trigeodetic for $q = 2$ (the Heawood graph), $(q + 1)$-geodetic for $q \geq 3$, and bigeodetic only in the degenerate case $q = 1$ ($C_6$).

Obtaining a geodetic graph from a symmetric design with $\lambda = 1$ requires an auxiliary construction rather than taking the point-line incidence graph directly. Two distinct options are the block-clique-cover construction $\mathcal{K}_n^*(r, k, \lambda)$ [1] and the flag graph construction associated with a projective-plane design [3]. Keeping these constructions separate avoids mixing up the underlying incidence graph with the derived geodetic block.

### 7.2. The bigeodetic case: $\lambda = 2$

When $\lambda = 2$, every pair of distinct points belongs to exactly two blocks. BIBD-based constructions use this double-incidence property as a starting point for bigeodetic graphs. Symmetric 2-$(v, k, 2)$ designs are biplanes. Another relevant graph construction must still control paths between all vertex types and at all distances; $\lambda = 2$ alone is not sufficient.

### 7.3. The trigeodetic case: $\lambda = 3$

When $\lambda = 3$, every pair of distinct points belongs to exactly three blocks. This gives a natural setting for controlling geodesic multiplicity by 3 in appropriate derived graphs. However, paths between point vertices, block vertices, point-block pairs, and additional vertices introduced by any construction must all be checked. The generalized hexagon underlying the Tutte 12-cage supplies a related incidence-geometric route to a diameter-6 trigeodetic graph, although it is not simply a BIBD with $\lambda = 3$.

### 7.4. Summary of the three cases

Table 6. Comparison of combinatorial design settings and global path constraints for geodetic, bigeodetic, and trigeodetic graphs.

| Property | Geodetic | Bigeodetic | Trigeodetic |
| --- | --- | --- | --- |
| Maximum geodesics | 1 | 2 | 3 |
| Common design parameter | $\lambda = 1$ | $\lambda = 2$ | $\lambda = 3$ |
| Typical design setting | Projective planes; Steiner systems $(k = 3, \lambda = 1)$ | Biplanes; triple systems $(k = 3, \lambda = 2)$ | Triplanes; triple systems $(k = 3, \lambda = 3)$ |
| Main incidence restriction | Every pair of points lies in at most 1 block $(\lambda = 1)$ | Every pair of points lies in at most 2 blocks $(\lambda = 2)$ | Every pair of points lies in at most 3 blocks $(\lambda = 3)$ |
| Key global requirement | Unique shortest paths | At most two shortest paths | At most three shortest paths |

## 8. A structural obstruction to large-diameter bigeodetic graphs

The Tutte 12-cage is bipartite, has minimum degree 3, and has diameter 6. Its antipodal pairs have three geodesics. This is not accidental and is consistent with a general obstruction for bigeodetic graphs.

**Theorem 8.1.** (*A bipartite graph with minimum degree at least 3 cannot be bigeodetic*) *Let* $\boldsymbol{G}$ *be a finite, connected, bipartite graph with* $\boldsymbol{\delta(G) \geq 3}$. *Then* $\boldsymbol{G}$ *is not bigeodetic.*

*Proof.* Choose any vertex $v \in V(G)$, and let $D_v = \max_{x \in V(G)} d(v, x)$. Choose a vertex $u$ satisfying $d(v, u) = D_v$. Consider any neighbour $w$ of $u$. By the triangle inequality,

$$d(v, w) \geq d(v, u) - 1 = D_v - 1$$

and $d(v, w) \leq d(v, u) + 1 = D_v + 1$. By the maximality of $D_v$, we also have $d(v, w) \leq D_v$. Therefore,

$$d(v, w) \in \{D_v - 1, D_v\}.$$

Because $G$ is bipartite, every edge joins vertices in opposite partition classes, and the parity of the distance from $v$ determines the partition class. Consequently, adjacent vertices cannot lie at equal distances from $v$. It follows that every neighbour of $u$ belongs to $\Gamma_{D_v - 1}(v)$. Since $\delta(u) \geq 3$, the vertex $u$ has at least 3 distinct neighbours in the preceding distance layer. Each of these neighbours gives a distinct geodesic from $v$ to $u$ by appending the edge joining that neighbor to $u$. Hence, $\sigma(v, u) \geq 3$, so $G$ cannot be bigeodetic. □

**Corollary 8.1.** *Every bigeodetic graph with minimum degree at least 3 must be nonbipartite*. □

This result has an immediate consequence for the construction problem. The incidence graphs of generalized polygons are bipartite. Consequently, any attempt to obtain a large-diameter bigeodetic graph directly from such an incidence graph, while retaining minimum degree at least 3, must fail. A successful construction must introduce a nonbipartite structure or modify the incidence graph in a way that changes this obstruction.

### 8.1. Why the trigeodetic case is different

The same maximum-distance argument forces at least 3 geodesics for some pair in a bipartite graph of minimum degree at least three. This does not contradict trigeodeticity. Indeed, 3 is precisely the permitted maximum. This explains why the Tutte 12 cage can simultaneously be:

- bipartite;
- cubic;
- distance-regular;
- of diameter 6;
- trigeodetic.

It also explains why the same construction cannot produce a bigeodetic graph under the same degree and bipartiteness conditions.

## 9. Implications for extending BIBD constructions

The preceding analysis suggests several directions for extending the classical construction $\mathcal{K}_n^*(r, k, \lambda)$ [1].

### 9.1. From BIBDs to generalized polygons

A BIBD controls the number of common blocks containing a pair of points. A generalized polygon controls local incidence and the lengths of shortest incidence cycles. The additional global information is valuable for large-diameter constructions. The generalized hexagon $GH(2, 2)$ yields a cubic incidence graph with girth 12, diameter 6, and at most three geodesics between any pair.

### 9.2. From $\lambda = 2$ to non-bipartite derived structures

The bipartite obstruction shows that a bigeodetic graph with minimum degree at least 3 cannot be obtained by simply retaining a bipartite incidence graph. A possible research direction is to derive a nonbipartite graph from a $\lambda = 2$ design, for example by adding carefully selected same-class edges, replacing incidence vertices with small gadgets, or using flag and dual-incidence constructions. Every modification must be checked for newly created shorter paths and additional geodesics.

### 9.3. From $\lambda = 3$ to diameter six

The Tutte 12-cage suggests generalized hexagon incidence structures as geometric models for trigeodetic graphs of diameter 6. A natural problem is to identify further incidence structures whose distance-regular intersection arrays satisfy $\prod_{j=1}^{i} c_j \leq 3$ at every distance. For non-distance-regular candidates, vertex pairs must instead be classified into geometric types and the geodesic bound verified for each type.

### 9.4. A proposed construction and research program

A systematic research program can be organized as follows. This program combines the local control provided by BIBDs with the global distance information provided by distance-regularity.

Table 7. Proposed seven-stage research program combining incidence structures with distance-layer analysis.

| Stage | Mathematical objective |
| --- | --- |
| 1 | Select a BIBD, generalized quadrangle, or generalized polygon. |
| 2 | Define a graph using points, blocks, flags, or derived incidences. |
| 3 | Establish regularity and vertex-connectivity. |
| 4 | Determine the distance layers. |
| 5 | Calculate intersection numbers or classify pair types. |
| 6 | Prove the maximum geodesic multiplicity. |
| 7 | Determine the diameter and compare with existing constructions. |

## 10. Concluding remarks

The comparison establishes several relationships between combinatorial designs, incidence geometry, distance-regularity, and geodesic multiplicity. First, BIBD constructions show that $\lambda$ provides an effective mechanism for controlling common incidences. The cases $\lambda = 1, \lambda = 2$, and $\lambda = 3$ give natural frameworks for geodetic, bigeodetic, and trigeodetic constructions; nevertheless, the global graph property must be proved from the resulting graph rather than inferred from $\lambda$ alone. Second, the Tutte 12-cage demonstrates that trigeodeticity can coexist with substantial diameter: its intersection array $\{3, 2, 2, 2, 2, 2; 1, 1, 1, 1, 1, 3\}$ explains why shortest paths are unique through distance 5 and why exactly 3 occur at distance 6. Third, full truncation of the incidence graphs of generalized $n$-gons of order $(q, q)$ $(n \in \{3, 4, 6\})$ yields three infinite families of $(q + 1)$-regular, $(q + 1)$-connected bigeodetic graphs of diameters 6, 8, and 12 while partial truncation of one color class in the cubic case $(q = 2, n \in \{4, 6\})$ produces the strictly trigeodetic, 3-connected flag graphs $\text{Flag}(GQ(2,2))$ and $\text{Flag}(H(2))$ of diameters 6 and 9. Fourth, $\text{Flag}(GQ(2,2))$ illustrates that a diameter-6 trigeodetic graph need not be distance-regular. Fifth, the bipartite obstruction distinguishes the bigeodetic and trigeodetic cases: a bipartite graph with minimum degree at least three necessarily has a pair joined by at least three shortest paths, so large-diameter bigeodetic constructions satisfying this degree condition must be nonbipartite. Finally, generalized polygons should be considered alongside BIBDs in the search for large-diameter $K$-geodetic graphs since BIBDs primarily control common blocks, whereas generalized polygons add global restrictions on cycles and distances.

The following questions arise:

(1) Can all distance-regular trigeodetic graphs be characterized through their intersection arrays?

(2) Can symmetric designs with $\lambda = 2$ or $\lambda = 3$ be combined with nonbipartite modifications to obtain larger diameters?

(3) Can one establish an infinite family of trigeodetic graphs with minimum degree and vertex-connectivity at least three and unbounded diameter?

The central conclusion is that constructing large-diameter $K$-geodetic graphs requires more than controlling local intersection multiplicity. It requires controlling how those local incidences propagate through successive distance layers. Distance-regularity provides an effective language for this purpose, while non-distance-regular flag constructions offer an alternative when uniform intersection numbers are too restrictive.

## Declaration of AI assistance

During the preparation of this manuscript on $K$-geodetic graphs of large diameter, the author used Claude Sonnet 5.5 (Anthropic) to assist with drafting text and generating the figures displayed in the paper. The research question was systematically formulated by the author. Because the initial AI-generated mathematical content contained numerous errors, the author independently checked, corrected, and revised the entire manuscript, including all definitions, proofs, statements, and figures. The author takes full responsibility for the mathematical accuracy, integrity, and final content of this publication.